# On the Upper Bounds of Lehmer Number’s Prime Factors

Xiaodong Zhuang
**Qingdao University, Shandong Province, China**
xdzhuang@qdu.edu.cn

## 1. Introduction

The Lehmer conjecture on Euler totient is a currently unsolved problem. To the best of the author’s knowledge, currently no definitive conclusion has been reached on the bounds of Lehmer number’s prime factors. In this paper, the upper bounds of the Lehmer number’s prime factors (especially the least and greatest one, namely $p_1$ and $p_k$) is analyzed.

## 2. An upper bound of the least prime factor $p_1$

A composite number $n$ is a Lehmer number if it satisfies: $\varphi(n)|n-1$, where $\varphi(n)$ is the Euler totient function[1]. The Lehmer conjecture states that there is no Lehmer number, which is still unproved[2,3,4]. A Lehmer number (if any) is squarefree, and has at least 7 prime factors[1]. Suppose a Lehmer number $n$ has $k$ distinct prime factors: $n = p_1p_2 \ldots p_k$. Its Euler function is: $\varphi(n) = (p_1-1)(p_2-1)\ldots(p_k-1)$. Then the prime factors satisfiy:

$$\left(\prod_{i=1}^{k} p_i\right) - 1 = u \cdot \prod_{i=1}^{k}(p_i - 1) \tag{1}$$

where $u$ is a positive integer.

For a Lehmer number, we consider the following ratio:

$$r = \frac{\prod_{i=1}^{k} p_i}{\prod_{i=1}^{k}(p_i-1)} > \frac{\prod_{i=1}^{k} p_i - 1}{\prod_{i=1}^{k}(p_i-1)} = u \tag{2}$$

Suppose that $p_1<p_2<\ldots<p_k$. Since $p_1$ is the least prime factor of $n$, we have:

$$r = \frac{\prod_{i=1}^{k} p_i}{\prod_{i=1}^{k}(p_i-1)} = \prod_{i=1}^{k}\frac{p_i}{p_i-1} = \prod_{i=1}^{k}\left(1+\frac{1}{p_i-1}\right) < \left(1+\frac{1}{p_1-1}\right)^k \tag{3}$$

Combine (2) and (3), we obtain:

$$\left(1+\frac{1}{p_1-1}\right)^k > u$$

and

$$p_1 < 1+\frac{1}{u^{1/k}-1} \tag{4}$$

Now we prove that $u \geq 2$. Since $k \geq 7$, we have:

$$1-\frac{1}{\prod_{i=1}^{k} p_i} > 1-\frac{1}{p_1}$$

Because $0 < 1 - 1/p_i < 1$, there is:

$$1-\frac{1}{\prod_{i=1}^{k} p_i} > \left(1-\frac{1}{p_1}\right) \cdot \prod_{i=2}^{k}\left(1-\frac{1}{p_i}\right) = \prod_{i=1}^{k}\left(1-\frac{1}{p_i}\right)$$

Multiply both sides of the above by $\prod_{i=1}^{k} p_i$, we have:

$$\prod_{i=1}^{k} p_i - 1 > \prod_{i=1}^{k} (p_i - 1)$$

and

$$u = \frac{\prod_{i=1}^{k} p_i - 1}{\prod_{i=1}^{k} (p_i - 1)} > 1$$

Because $u$ is a positive integer, we have $u \geq 2$. This completes the proof.

Moreover, combine equation (4) with $u \geq 2$, we have:

$$p_1 < 1 + \frac{1}{2^{1/k} - 1} \tag{5}$$

This is an upper bound of $p_1$ with an expression of only one variable $k$.

In the following, (5) is simplified by the lemma:

**Lemma** It holds for any positive integer $k$ that $2^{1/k} - 1 > (log2)/k$.

**Proof** Because $e^x > 1 + x$ holds for any $x > 0$, let $x = (log2)/k > 0$, then we have:

$$e^x = 2^{1/k} > 1 + x = 1 + (log2)/k$$

which is:

$$2^{1/k} - 1 > (log2)/k \tag{6}$$

Combine (6) with (5), we have:

$$p_1 < 1 + \frac{k}{(log2)} \tag{7}$$

which is a weaker but simplified bound than (5).

## 3. The improvement of $p_1$’s upper bound

In Section 2, the inequality of (3) is obtained by replacing $p_i$ with $p_1$. However, some prime factors may be much larger than $p_1$, so that the derived upper bound of $p_1$ is relatively weak. In the following, some stronger constraints of $p_i$ lead to better estimation of $p_1$’s upper bound.

For Lehmer number $n$, its distinct prime factors are $p_1$, $p_2$, …, $p_k$, and $p_i < p_{i+1}$. It holds that $p_i \geq p_1 + 2(i - 1)$ because the $i$-th prime factor is not less than the ($i$-1)-th odd integer after $p_1$. Therefore,

$$r = \frac{\prod_{i=1}^{k} p_i}{\prod_{i=1}^{k} (p_i - 1)} = \prod_{i=1}^{k} \left(1 + \frac{1}{p_i - 1}\right) \leq \prod_{i=1}^{k} \left(1 + \frac{1}{p_1 + 2i - 3}\right)$$

Take the logarithm of both sides of the above, we have:

$$\sum_{i=1}^{k} \ln\left(1 + \frac{1}{p_1 + 2i - 3}\right) \geq \ln r$$

Because there is $\ln(1+x) < x$ when $x > 0$, we have:

$$\sum_{i=1}^{k} \frac{1}{p_1 + 2i - 3} \geq \ln r$$

According to (2), $r > u$, then we have:

$$\sum_{i=1}^{k} \frac{1}{p_1 + 2i - 3} > \ln u \tag{8}$$

In the following, the definite integral is used to replace the left side of (8) with an analytic expression. Consider the definite integral of function $f(x) = 1/x$ over the interval $[\, p_1\text{-}3 , p_1\text{+}2k\text{-}3 \,]$. As shown in Fig. 1, this interval is divided into $k$ sub-intervals of length 2. Note that the function values at the right endpoint of each sub-interval exactly correspond to the terms in the sum on the left side of (8). Moreover, multiply these function values by 2, we get the areas of the rectangles on each sub-interval. Because $f(x)$ is decreasing when $x>0$, the definite integral of $f(x)$ over $[\, p_1\text{-}3 , p_1\text{+}2k\text{-}3]$ is larger than the sum of the rectangles’ areas. Hence the left side of (8) can be replaced by analytic expression.

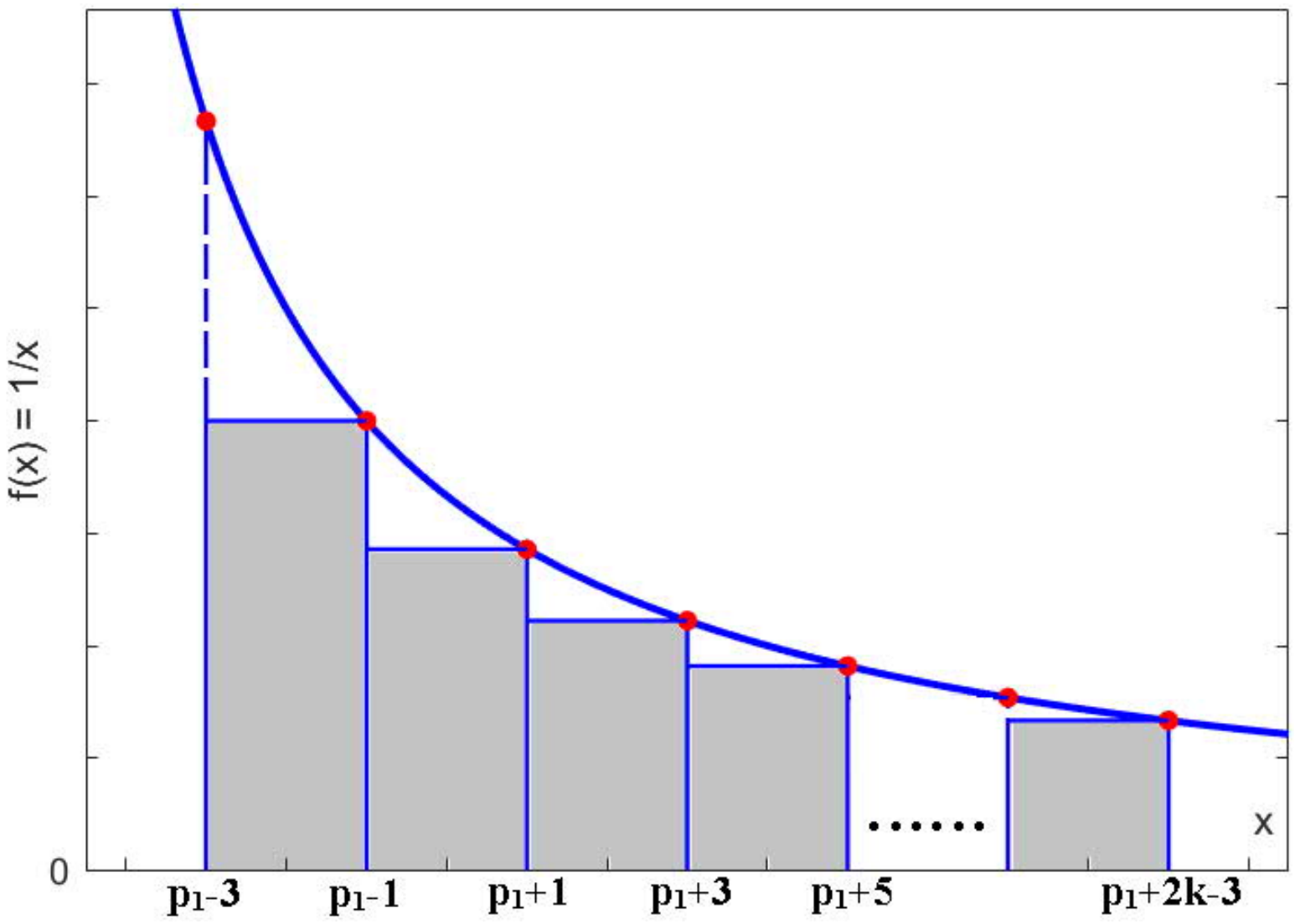

Fig. 1 Establishing connection between the definite integral and discrete summation

First, consider the case when $p_1>3$. We have:

$$\sum_{i=1}^{k} 2 \cdot \frac{1}{p_1 + 2i - 3} < \int_{p_1-3}^{p_1+2k-3} \frac{1}{x} dx = \ln x \,|_{p_1-3}^{p_1+2k-3} = \ln \frac{p_1 + 2k - 3}{p_1 - 3} = \ln \left(1 + \frac{2k}{p_1 - 3}\right)$$

and

$$\sum_{i=1}^{k} \frac{1}{p_1 + 2i - 3} < \frac{1}{2} \ln \left(1 + \frac{2k}{p_1 - 3}\right)$$

Combine the above and (8), we have:

$$\frac{1}{2} \ln \left(1 + \frac{2k}{p_1 - 3}\right) > \ln u$$

and

$$p_1 < \frac{2k}{u^2 - 1} + 3 \tag{9}$$

Second, consider the case when $p_1=3$. Obviously, (9) holds for $p_1=3$. Therefore, (9) gives an upper bound of the least prime factor of $n$. Considering $u \geq 2$, we get $p_1$’s upper bound containing only one variable $k$:

$$p_1 < \frac{2}{3}k + 3 \tag{10}$$

which is a stronger upper bound than (7) (note that $k \geq 7$).

## 4. The upper bound of $p_2$

Using the method proposed in Section 3, the upper bound of $p_2$ ($n$'s second small prime factor) can also be estimated. Rewrite the ratio $r$ as:

$$r = \frac{\prod_{i=1}^{k} p_i}{\prod_{i=1}^{k} (p_i - 1)} = \prod_{i=1}^{k} \left(1 + \frac{1}{p_i - 1}\right) = \left(1 + \frac{1}{p_1 - 1}\right) \prod_{i=2}^{k} \left(1 + \frac{1}{p_i - 1}\right)$$

Since $p_1 \geq 3$, we have $1 + 1/(p_1 - 1) \leq 3/2$. Therefore,

$$r \leq \frac{3}{2} \cdot \prod_{i=2}^{k} \left(1 + \frac{1}{p_i - 1}\right) \leq \frac{3}{2} \cdot \prod_{i=2}^{k} \left(1 + \frac{1}{p_2 + 2i - 5}\right)$$

Similar to the derivation in Section 3, take the logarithm of both sides of the above, and apply $\ln(1 + x) < x$, we have:

$$\sum_{i=2}^{k} \frac{1}{p_2 + 2i - 5} + \ln \frac{3}{2} \geq \ln r > \ln u$$

Using the same way in Section 3, we replace the left side of the above with an analytic expression. Consider the definite integral of $f(x) = 1/x$ over the interval $[p_2-3 , p_2+2k-5]$. Divide this interval into sub-intervals of length 2. Due to the decreasing of $f(x) = 1/x$ in this interval, we have:

$$\sum_{i=2}^{k} 2 \cdot \frac{1}{p_2 + 2i - 5} < \int_{p_2-3}^{p_2+2k-5} \frac{1}{x} dx = \ln x \Big|_{p_2-3}^{p_2+2k-5} = \ln \frac{p_2 + 2k - 5}{p_2 - 3} = \ln \left(1 + \frac{2k - 2}{p_2 - 3}\right)$$

and

$$\sum_{i=2}^{k} \frac{1}{p_2 + 2i - 5} < \frac{1}{2} \cdot \ln \left(1 + \frac{2k - 2}{p_2 - 3}\right)$$

Therefore,

$$\frac{1}{2} \cdot \ln \left(1 + \frac{2k - 2}{p_2 - 3}\right) + \ln \frac{3}{2} > \ln u$$

$$\ln \left(1 + \frac{2k - 2}{p_2 - 3}\right) > 2 \ln \left(\frac{2}{3} u\right)$$

$$1 + \frac{2k - 2}{p_2 - 3} > \frac{4}{9} u^2$$

and

$$p_2 < \frac{2k - 2}{\frac{4}{9} u^2 - 1} + 3 \tag{11}$$

(11) is an upper bound for $p_2$. Moreover, consider $u \geq 2$, there is:

$$p_2 < \frac{18}{7}k + \frac{3}{7} \tag{12}$$

For the larger prime factors of $n$, the upper bound estimated by this method become much weaker. For example:

$$p_3 < \frac{2k-4}{\frac{8}{15}u^2 - 1} + 3 \tag{13}$$

Considering $u \geq 2$, there is:

$$p_3 < \frac{450}{31}k - \frac{807}{31} \tag{14}$$

## 5. The constraint of the greatest prime factor $p_k$

Suppose Lehmer number $n = p_1 p_2 \ldots p_k$. Let $m = (p_1\text{-}1)(p_2\text{-}1)\ldots(p_k\text{-}1)$. To estimate the upper bound of $p_k$, first we prove the following lemma.

**Lemma** If $p_i$ is a prime factor of Lehmer number $n$, it holds that $(p_i - 1)|(n/p_i - 1)$.

**Proof** Because $n = p_i \cdot (n/p_i)$ and $p_i \equiv 1 \ mod(p_i - 1)$, we have $n \equiv n/p_i \ mod(p_i - 1)$. Therefore, $(n - 1) \equiv (n/p_i - 1) \ mod \ (p_i - 1)$. Since Lehmer number $n$ satisfies: $(p_i - 1)|(n - 1)$, we have $(p_i - 1)|(n/p_i - 1)$. This completes the proof.

Let $r_i = (n/p_i - 1)/(p_i - 1) \in Z^+$. Now we prove $r_i \geq 2$ using contradiction. Suppose $r_i = 1$, then $n/p_i - 1 = p_i - 1$, i.e. $n = p_i \cdot p_i$. This contradicts the fact that Lehmer number is square-free. Therefore, the assumption does not hold. This completes the proof.

Then an inequality can be derived from $r_i = (n/p_i - 1)/(p_i - 1)$ considering $r_i \geq 2$. We have:

$$\frac{n}{p_i} - 1 = r_i \cdot (p_i - 1) \geq 2(p_i - 1)$$

Therefore,

$$2p_i^2 - p_i - n \leq 0$$

Solving the above inequality for $x$, we obtain:

$$p_i \leq \frac{1 + \sqrt{1 + 8n}}{4} \qquad\qquad i = 1,2, \ldots , k$$

Especially, for the greatest prime factor $p_k$, there is:

$$p_k \leq \frac{1 + \sqrt{1 + 8n}}{4} = \frac{1}{4} + \sqrt{\frac{1}{16} + \frac{n}{2}}$$

It is easy to verify that the right side of the above is less than $\sqrt{n/2} + 1$. Hence, $p_k < \sqrt{n/2} + 1 \leq \sqrt{n/2}$. Let $Q = \prod_{i=1}^{k-1} p_i$, then $n = p_k \cdot Q$. We have:

$$p_k \leq \sqrt{\frac{n}{2}} = \sqrt{\frac{p_k \cdot Q}{2}}$$

Solving the above inequality for $p_k$, we have:

$$p_k < \frac{Q}{2} = \frac{1}{2}\prod_{i=1}^{k-1} p_i \tag{15}$$

The above gives a constraint on the greatest prime factor of Lehmer number: it is less than the half of the product of all the other prime factors.

## 6. The improvement of $p_k$’s upper bound

Let $D = \prod_{i=1}^{k-1}(p_i - 1)$, and $Q = \prod_{i=1}^{k-1} p_i$. Then the divisibility condition satisfied by the Lehmer number can be rewritten as:

$$Qp_k - 1 = uD(p_k - 1)$$

and we have:

$$(uD - Q)p_k = uD - 1$$

$$p_k = \frac{uD - 1}{uD - Q} = 1 + \frac{Q - 1}{uD - Q}$$

Let $m = uD - Q$, there is:

$$p_k = 1 + \frac{Q - 1}{m} \tag{16}$$

Next we prove $m > 1$ by contradiction. Suppose $m = 1$, Equation (16) turns to $p_k = Q$, which contradicts the fact that $p_k$ is a prime number. Therefore, $m > 1$ holds.

Moreover, since $D$ is even, $uD$ is also even, but $Q$ is odd, hence $m = uD - Q$ is odd. Therefore, $m \geq 3$. Combine this with (16), a stronger upper bound of $p_k$ is obtained:

$$p_k = 1 + \frac{Q - 1}{m} \leq 1 + \frac{Q - 1}{3} = \frac{Q + 2}{3} \tag{17}$$

## 7. Discussion

In this paper, the upper bounds of the prime factors of Lehmer number is analyzed, and some primary results are obtained. Further work needs the consideration of more constraints on these prime factors in number theory and algebra (i.e. group and ring theory), so that the upper bounds may be further improved.